\documentclass[oneside,a4paper,11pt,notitlepage]{article}

\usepackage[T1]{fontenc}
\usepackage[utf8]{inputenc}
\usepackage{lmodern}
\usepackage[english]{babel}

\usepackage[left=0.8in, right=0.8in, top=1.5in, bottom=1.5in]{geometry}

\usepackage{amsmath}
\usepackage{amsthm}
\usepackage{amssymb}
\usepackage{mathtools}
\usepackage{mathrsfs}
\usepackage[normalem]{ulem}

\usepackage[
colorlinks=true,
urlcolor=teal,
citecolor=teal,
linkcolor=teal,
breaklinks=true]
{hyperref}

\usepackage[
	noabbrev,
	capitalize,
	nameinlink
]{cleveref}

\usepackage{bookmark}

\usepackage[dvipsnames]{xcolor}
\usepackage{graphicx}
\usepackage{url}

\usepackage{enumitem}

\numberwithin{equation}{section}

\theoremstyle{plain}
\newtheorem{theorem}{Theorem}[section]
\newtheorem{lemma}[theorem]{Lemma}
\newtheorem{proposition}[theorem]{Proposition}
\newtheorem{corollary}[theorem]{Corollary}

\theoremstyle{definition}

\newtheorem{example}[theorem]{Example}
\newtheorem{remark}[theorem]{Remark}

\newcommand{\di}{\,\mathrm{d}}
\newcommand{\N}{\mathbb{N}}
\newcommand{\R}{\mathbb{R}}

\DeclarePairedDelimiter{\scalar}{\langle}{\rangle}
\DeclarePairedDelimiter{\set}{\{}{\}}

\allowdisplaybreaks

\usepackage{tikz}
\usetikzlibrary{arrows.meta,calc}

\newcommand{\B}{\mathbb B}
\newcommand{\Sph}{\mathbb S}
\newcommand{\M}{\mathcal M}
\newcommand{\Kclass}{\mathcal K}
\newcommand{\eps}{\varepsilon}
\newcommand{\weakstarto}{\overset{*}{\rightharpoonup}}

\DeclareMathOperator{\conv}{conv}
\DeclareMathOperator{\dist}{dist}

\DeclareMathOperator{\diver}{div}

\DeclarePairedDelimiter{\abs}{\lvert}{\rvert}

\title{\textbf{On the monotonicity of weighted mean curvature integrals for nested convex bodies}}
\author{Rossano Sannipoli and Giorgio Stefani}
\date{}

\newcommand{\Addresses}{{%
  \bigskip

  \noindent\textit{E-mail address}, R.~Sannipoli: \texttt{rossano.sannipoli@fjfi.cvut.cz}

  \medskip
  \noindent\textsc{Department of Mathematics, Faculty of Nuclear Sciences and Physical Engineering, Czech Technical University in Prague, Trojanova 13, 120 00, Prague, Czech Republic.}

  \medskip

  \noindent\textit{E-mail address}, G.~Stefani: \texttt{giorgio.stefani@unipd.it}

  \medskip
  \noindent\textsc{Università degli Studi di Padova, Dipartimento di Matematica ``Tullio Levi-Civita'', Via Trieste 63, 35121 Padova (PD), Italy.}

  \par\nopagebreak
}}

\begin{document}

\maketitle

\begin{abstract}
We study weighted mean curvature integrals of convex bodies in $\mathbb R^n$, obtained by integrating a non-negative weight against the mean curvature measure. We prove that such a functional is monotone under inclusion if and only if it is a constant multiple of the second quermassintegral. We also establish a sharp quantitative version of the monotonicity of the total mean curvature for $n\geq 3$, with a complete characterization of the equality cases.\\

\end{abstract}

\section{Introduction}

Monotonicity under inclusion is one of the most basic properties of the classical geometric functionals on convex bodies. Here, a \emph{convex body} in $\R^n$ is a compact convex set with non-empty interior. In particular, the monotonicity of mixed volumes implies that every quermassintegral is monotone with respect to set inclusion; see~\cite{Sc}. After volume and perimeter, the next functional in this hierarchy is the \emph{total mean curvature}, and it is the subject of this paper.

Throughout the paper, the \emph{mean curvature} of a smooth convex hypersurface in $\R^n$ is normalized as
\begin{equation}\label{eq:normalization}
 H=\frac{1}{n-1}\sum_{i=1}^{n-1}\kappa_i,
\end{equation}
where $\kappa_1,\dots,\kappa_{n-1}$ are the principal curvatures with respect to the outer unit normal. They are non-negative on convex hypersurfaces, and the unit sphere has $H=1$. For a smooth convex body $K$, the total mean curvature is $\int_{\partial K}H\di\mathscr H^{n-1}$. For a general convex body $K\subseteq\R^n$, the curvature density is replaced by the \emph{mean curvature measure} $\mu_K^H$~(see \cite{federer1959curvature,Sc}). This is a non-negative Radon measure concentrated on $\partial K$. It coincides with $H\,\mathscr H^{n-1}\big|_{\partial K}$ when $\partial K$ is smooth, and it depends continuously on $K$ with respect to the Hausdorff distance. With the Steiner normalization of the quermassintegrals, its total mass is
\begin{equation}\label{eq:intro-M}
 \M(K)=\mu_K^H(\partial K)=n\,W_2(K).
\end{equation}

In this paper, we study two questions about the monotonicity of $\M$. First, how rigid is it, that is, can a non-trivial weight be inserted into $\M$ without destroying monotonicity? Second, we aim at a quantitative version of the monotonicity of $\M$, bounding from below the increase of the total mean curvature between two nested convex bodies in terms of their Hausdorff distance.

\subsection{Rigidity}

For a non-negative Borel function $f\in L^1_{\mathrm{loc}}(\R^n)$, the \emph{weighted mean curvature integral} of a convex body $K\subseteq\R^n$ is
\begin{equation}\label{eq:If}
 I_f(K):=\int_{\partial K}f\di\mu_K^H
\in[0,+\infty].
\end{equation}
We ask for which weights $f$ the functional $I_f$ is still monotone under inclusion. The authors in~\cite{saracco2024monotonicity} addressed the analogous question for weighted perimeters: the weighted perimeter is monotone on nested convex bodies only if the density is constant almost everywhere. Monotonicity has also been studied for anisotropic and non-local perimeters~\cite{Stefani2018,GS2024} and for integral functionals involving area measures of convex bodies~\cite{CHS2017}.

Curvature measures bring a new feature into this problem. Since $\mu_K^H$ is in general singular with respect to the Lebesgue measure, the value of $I_f$ depends on the Borel representative of $f$, and not only on its Lebesgue equivalence class. This is clearest in the plane. If $K\subseteq\R^2$ is a convex polygon with vertices $x_1,\dots,x_N$ and interior angles $\alpha_1,\dots,\alpha_N$, then $\mu_K^H=\sum_i(\pi-\alpha_i)\,\delta_{x_i}$ (see \cref{rem:polygon}), and therefore
\begin{equation*}
 I_f(K)=\sum_{i=1}^N f(x_i)\,(\pi-\alpha_i).
\end{equation*}
So, in dimension two, the functional reads the exact values of the weight at the vertices of polygons. In higher dimensions, the mean curvature measure may still charge $(n-2)$-dimensional edges, but it never charges single points (see \cref{lem:edges}). A characterization of monotone weights must therefore specify the role of the representative, and the answer turns out to depend on the dimension.

\begin{theorem}\label{thm:rigidity}
Let $n\geq2$ and let $f\colon\R^n\to[0,+\infty]$ be a Borel function in $L^1_{\mathrm{loc}}(\R^n)$.
The following are equivalent:
\begin{enumerate}[label=(\roman*),itemsep=1ex,topsep=1ex,leftmargin=3em]

\item
\label{item:rigidity_mono}
$I_f(A)\leq I_f(B)$ for every pair of nested convex bodies $A\subseteq B$ in $\R^n$;

\item
\label{item:rigidity_const}
there exists $c\geq0$ such that $I_f(K)=c\,\M(K)$ for every convex body $K$ in $\R^n$.
\end{enumerate}
Moreover, if these conditions hold, then $f=c$ $\mathscr L^n$-a.e.\ in $\R^n$ and, if $n=2$, then $f(x)=c$ for every $x\in\R^2$.
\end{theorem}

The theorem shows that the only monotone weighted mean curvature integrals are constant multiples of the total mean curvature. It is stated at the level of the functional rather than the weight, since almost-everywhere constancy of $f$ is necessary but not sufficient for monotonicity (see \cref{ex:ae}). Moreover, when $n\geq3$, changing the value of a constant weight at a single point does not affect $I_f$ (see \cref{ex:point}). Thus, the functional does not determine the weight pointwise in these dimensions. In contrast, in dimension two, monotonicity forces pointwise constancy. In particular, for continuous weights, monotonicity is equivalent to being a non-negative constant in every dimension.

The proof of \cref{thm:rigidity} relies on a reduction to the weighted perimeter problem in one lower dimension. By approximating a convex body $K$ contained in an $(n-1)$-dimensional affine hyperplane $\Pi$ with a thin cylinders in $\mathbb R^n$, we show that the corresponding mean curvature integrals converge to $\frac{\pi}{n-1}$ times the weighted perimeter of $K$ in $\Pi$ (see \cref{lem:thin}). This allows us to exploit the rigidity result of~\cite{saracco2024monotonicity}.
\subsection{Quantitative monotonicity}

We now turn to a quantitative version of the monotonicity of the total mean curvature. Given two nested convex bodies $A\subsetneq B$, we look for a lower bound on $\M(B)-\M(A)$ in terms of the Hausdorff distance between $A$ and $B$. For the perimeter, sharp quantitative estimates of this kind are known~\cite{CGLP15,CGLP16,LL08,Stefani2018}, and the non-local perimeter was treated in~\cite{GS2024}. We also refer to~\cite{LS2025,PT2019,DKL2024} for related isoperimetric-type inequalities involving curvature integrals and boundary moments. In the plane, $\M\equiv2\pi$ on all convex bodies by the Gauss--Bonnet theorem, so no positive lower bound is possible there, and we restrict to $n\geq3$.

We fix some notation. Given $d\geq2$, we let $\omega_d=\mathscr L^d(\B^d)$ be the Lebesgue measure of the closed unit ball $\B^d$ in $\R^d$. The $(d-1)$-dimensional \emph{perimeter} of a convex body $K\subseteq\R^d$ is $P(K)=\mathscr H^{d-1}(\partial K)$. We write $W_j^{(d)}$ for the $j$-th quermassintegral in $\R^d$ when the ambient dimension needs to be specified, and we omit the superscript for bodies in $\R^n$. Finally, $d_H$ denotes the Hausdorff distance.

\begin{theorem}[Sharp quantitative monotonicity]\label{thm:quantitative}
Let $n\geq3$ and let $A\subsetneq B$ be two nested convex bodies in $\R^n$. Set $h=d_H(A,B)>0$ and choose $b\in B$ and $a\in A$ such that
$\dist(b,A)=|b-a|=h$.
Let
$\Pi=\set*{x\in\R^n:\scalar{x-a,b-a}=0}$
and let $K=B\cap\Pi$, regarded as a convex body in the $(n-1)$-dimensional affine space $\Pi\simeq\R^{n-1}$.
Let $R>0$ be the radius of an $(n-1)$-dimensional ball with the same perimeter as $K$, that is,
\begin{equation}\label{eq:radius}
 P(K)
=
(n-1)\,\omega_{n-1}\,R^{n-2}.
\end{equation}
Then
\begin{equation}\label{eq:main-bound}
W_2(B)-W_2(A)
\ge
\frac{\omega_{n-1}}{n}
\,
R^{n-3}
\,
\left(h-R\arctan\!\left(\tfrac{h}{R}\right)\right).
\end{equation}
Inequality~\eqref{eq:main-bound} is sharp for every $h,R>0$. Equality holds if and only if $A=B\cap\Pi^-$ and $B=A\cup\conv(K\cup\{b\})$, where $\Pi^-=\set*{x\in\R^n:\scalar{x-a,b-a}\leq0}$ and $K$ is an $(n-1)$-dimensional closed ball in $\Pi$ centered at $a$.
\end{theorem}

\begin{remark}[The case $n=2$]
If $n=2$, then the total mean curvature of every convex body is $2\pi$, so no strictly positive estimate is possible.
\end{remark}

\begin{remark}
In the notation of \cref{thm:quantitative}, inequality~\eqref{eq:main-bound} implies the simpler bound
\begin{equation}\label{eq:rational-bound}
W_2(B)-W_2(A)
\ge
\frac{\omega_{n-1}}{3n}
\,
\frac{R^{n-3}
\,h^3}{R^2+h^2}.
\end{equation}
\end{remark}

The lower bound in~\eqref{eq:main-bound} depends only on the Hausdorff distance $h$ and on the perimeter of the section $K$. Equality is attained, for instance, when $A=R\,\B^{n-1}\times[-L,0]$ is a cylinder and $B$ is obtained by adding to $A$ the right circular cone of height $h$ having the upper base of $A$ as its base (see \cref{prop:sharpness}).

The idea behind \cref{thm:quantitative} is that the worst enlargement of $A$ is a cone. Since $A$ lies on one side of $\Pi$, and $B$ contains the cone over $K$ with apex $b$ by convexity, the valuation property of $W_2$ reduces~\eqref{eq:main-bound} to an estimate of the increase in total mean curvature produced by raising a cone over a flat base. Given $h>0$ and a convex body $K\subseteq\R^{n-1}$ containing the origin, we identify $K$ with $K\times\set*{0}\subseteq\R^n$ and set
\begin{equation}\label{eq:cone-definition}
 C_h(K)=\conv(K\cup\{he_n\}),\quad
 D_h(K):=n\bigl(W_2(C_h(K))-W_2(K)\bigr),
\end{equation}
where both quermassintegrals are computed in $\R^n$. The key result is the following symmetrization inequality for this conical deficit, in the spirit of the analogous results for the perimeter~\cite{CGLP15,CGLP16,GS2024,LL08,Stefani2018}.

\begin{theorem}[Symmetrization of the conical deficit]\label{thm:cone}
Let $n\geq3$, $h>0$, and let $K\subseteq\R^{n-1}$ be a convex body containing the origin. Let $R>0$ be such that the ball $K^\sharp=R\B^{n-1}$ has the same perimeter as $K$.
Then
\begin{equation}\label{eq:cone-rearrangement}
D_h(K)\geq D_h(K^\sharp)
=\omega_{n-1}R^{n-3}\left(h-R\arctan\!\left(\tfrac hR\right)\right).
\end{equation}
Equality in~\eqref{eq:cone-rearrangement} holds if and only if $K=K^\sharp$.
\end{theorem}

Unlike classical Steiner or Schwarz symmetrization, the rearrangement in \cref{thm:cone} preserves the perimeter of the base, rather than its volume. For related level-set symmetrizations, see~\cite{amato2023sharp,masiello2025quantitative}. The proof relies on an integral representation of $D_h(K)$ in terms of the support function of $K$ and its area measure of order $n-3$ (see \cref{prop:representation}), from which the inequality and its equality cases follow by Jensen's inequality, Minkowski's integral formula and the Aleksandrov--Fenchel inequalities.

\medskip

\textit{Organization of the paper}. In \cref{sec:preliminaries} we recall the necessary background on tangential calculus, quermassintegrals and curvature measures, and we compute the mean curvature measure along edges and on flat bodies. \cref{sec:rigidity} contains the proof of \cref{thm:rigidity} and the examples discussed above. \cref{sec:cones} is devoted to the representation formula for the conical deficit and to the proof of \cref{thm:cone}. Finally, \cref{thm:quantitative} is proved in \cref{sec:quantitative}.

\section{Basic facts and preliminary results}\label{sec:preliminaries}

In this section, $d\geq2$ is a generic dimension, since the results below are applied both in $\R^n$ and in $\R^{n-1}$ (and, in \cref{rem:polygon}, in $\R^2$). In the other sections, $n$ always denotes the dimension of the ambient space.

\subsection{Tangential calculus and mean curvature}\label{subsec:tangential}

Let $M\subseteq\R^d$ be a hypersurface of class $C^2$ with unit normal $\nu_M\in C^1(M;\Sph^{d-1})$, chosen as the outer one when $M=\partial E$. For $X\in C^1(M;\R^d)$ and $u\in C^1(M)$, the \emph{tangential divergence} and the \emph{tangential gradient} on $M$ are
\[
\diver_M X=\diver X-\scalar{DX\,\nu_M,\nu_M}
\quad\text{and}\quad
\nabla_M u=\nabla u-\scalar{\nabla u,\nu_M}\,\nu_M,
\]
where $X$ and $u$ are extended in a $C^1$ way to a neighborhood of $M$; both quantities do not depend on the extension. Here and in the following, $\diver$ and $\nabla$ without subscript denote the Euclidean divergence and gradient, while $\diver_M$ and $\nabla_M$ always denote the tangential ones.
The differential of $\nu_M$ at $x\in M$ is a self-adjoint linear map of $T_xM$, the \emph{Weingarten map}, whose eigenvalues $\kappa_1(x),\dots,\kappa_{d-1}(x)$ are the \emph{principal curvatures} of $M$ at $x$. We let $H_0=1$ and
\begin{equation}\label{eq:symmetric-functions}
H_k=\binom{d-1}{k}^{-1}\sum_{1\leq i_1<\dots<i_k\leq d-1}\kappa_{i_1}\cdots\kappa_{i_k},
\quad k=1,\dots,d-1,
\end{equation}
be the normalized elementary symmetric functions of the principal curvatures. In particular, the (normalized) \emph{mean curvature} of $M$ is
\begin{equation}\label{eq:mean-curvature-div}
H_M=\frac{1}{d-1}\sum_{i=1}^{d-1}\kappa_i=\frac{1}{d-1}\,\diver_M\nu_M,
\end{equation}
in accordance with~\eqref{eq:normalization}. If $\nu_M$ is extended as a unit vector field, then $\scalar{D\nu_M\,\nu_M,\nu_M}=0$, and thus the Euclidean divergence of this extension satisfies $\diver\nu_M=\diver_M\nu_M=(d-1)H_M$ on $M$.
The principal curvatures of the boundary of a convex set are non-negative. A convex body $K\subseteq\R^d$ is \emph{of class $C^2_+$} (respectively, \emph{$C^\infty_+$}) if $\partial K$ is of class $C^2$ (respectively, $C^\infty$) and all its principal curvatures are strictly positive.

We shall use the following \emph{tangential divergence theorem} (see, for instance, \cite{Maggi2012});

\begin{theorem}[Tangential divergence theorem]\label{thm:tangential-divergence}
Let $M\subseteq\R^d$ be a compact hypersurface of class $C^2$ without boundary, with unit normal $\nu_M$ and mean curvature $H_M$ as in~\eqref{eq:mean-curvature-div}. Then, for every $X\in C^1(M;\R^d)$,
\begin{equation}\label{eq:tangential-divergence}
\int_M\diver_M X\di\mathscr H^{d-1}
=(d-1)\int_M H_M\,\scalar{X,\nu_M}\di\mathscr H^{d-1}.
\end{equation}
In particular, if $X$ is tangent to $M$, then $\int_M\diver_M X\di\mathscr H^{d-1}=0$.
\end{theorem}

Finally, if $M=\set*{(x,u(x)):x\in\Omega}$ is the graph of $u\in C^2(\Omega)$, with $\Omega\subseteq\R^{d-1}$ open, oriented by the upward unit normal
\begin{equation}\label{eq:normal-graph}
\nu_M(x,u(x))=\frac{(-\nabla u(x),1)}{\sqrt{1+|\nabla u(x)|^2}}.
\end{equation}
then the area element of $M$ is $\sqrt{1+|\nabla u|^2}\di x$ and, with $\diver$ and $\nabla$ the Euclidean divergence and gradient in $\R^{d-1}$,
\begin{equation}\label{eq:mean-curvature-graph}
H_M(x,u(x))
=-\frac{1}{d-1}\,\diver\!\left(\frac{\nabla u(x)}{\sqrt{1+|\nabla u(x)|^2}}\right).
\end{equation}

\subsection{Quermassintegrals}\label{subsec:quermass}

In this and next subsections we collect some standard facts on quermassintegrals, support functions and area measures, mainly following Schneider's monograph~\cite{Sc}. Given $d\geq2$, we let $\Kclass^d$ be the family of non-empty compact convex subsets of $\R^d$, including lower-dimensional ones. The \emph{Minkowski sum} of $L,M\in\Kclass^d$ is $L\oplus M=\set*{x+y:x\in L,\ y\in M}$. For $z\in\R^d$, we write $K+z=K\oplus\set*{z}$ for the translate of $K$ by $z$, while $\times$ always denotes the Cartesian product. By Steiner's formula, for every $K\in\Kclass^d$ the volume of the outer parallel body $K\oplus t\B^d$ is a polynomial in $t\geq0$, and we define the \emph{quermassintegrals} $W_j^{(d)}(K)$, $j=0,1,\dots,d$, through
\begin{equation}\label{eq:Steiner}
 |K\oplus t\B^d|=\sum_{j=0}^d\binom dj \,W_j^{(d)}(K)\,t^j
 \quad\text{for every}\ t\geq0.
\end{equation}
We now recall the properties of the quermassintegrals used in the following; see~\cite[Chapters~4--7]{Sc} for their proofs.
Each $W_j^{(d)}$ is continuous with respect to Hausdorff convergence, invariant under rigid motions and monotone under inclusion. Moreover, $W_j^{(d)}$ is positively homogeneous of degree $d-j$, that is,
\begin{equation}\label{eq:homogeneity}
W_j^{(d)}(tK)=t^{d-j}\,W_j^{(d)}(K)
\quad\text{for every}\ t>0,
\end{equation}
and it is a valuation, that is, if $L,M,L\cup M\in\Kclass^d$, then
\begin{equation}\label{eq:valuation}
 W_j^{(d)}(L\cup M)+W_j^{(d)}(L\cap M)
 =W_j^{(d)}(L)+W_j^{(d)}(M).
\end{equation}
The first and the last quermassintegrals are $W_0^{(d)}(K)=|K|$ and $W_d^{(d)}(K)=\omega_d$, while $d\,W_1^{(d)}(K)=P(K)=\mathscr H^{d-1}(\partial K)$ whenever $K$ is a convex body. More generally, if $K$ is a convex body of class $C^2_+$, then
\begin{equation}\label{eq:quermass-curvature}
 d\,W_j^{(d)}(K)=\int_{\partial K}H_{j-1}\di\mathscr H^{d-1}
 \quad\text{for}\ j=1,\dots,d,
\end{equation}
where $H_k$ is as in~\eqref{eq:symmetric-functions} for $M=\partial K$. In particular, $d\,W_2^{(d)}(K)$ is the total mean curvature of $\partial K$, with the normalization~\eqref{eq:normalization}.
Finally, if $d\geq3$ and $K$ is a convex body, then the Aleksandrov--Fenchel inequality for quermassintegrals gives
\begin{equation}\label{eq:AF-quermass}
 W_2^{(d)}(K)
 \geq
 \omega_d\left(\frac{W_1^{(d)}(K)}{\omega_d}\right)^{\frac{d-2}{d-1}},
\end{equation}
with equality if and only if $K$ is a ball.

\subsection{Support function and area measures}\label{subsec:support}

Let $K\subseteq\R^d$ be a convex body. Its \emph{support function} is
\[
s_K(\xi)=\max_{y\in K}\scalar{y,\xi},
\quad \xi\in\Sph^{d-1}.
\]
If $0\in K$ (respectively, $0\in\operatorname{int}(K)$), then $s_K\geq0$ (respectively, $s_K>0$). Moreover, $s_{L\oplus M}=s_L+s_M$ and, for any two convex bodies $L,M\subseteq\R^d$,
\begin{equation}\label{eq:hausdorff-support}
d_H(L,M)=\max_{\xi\in\Sph^{d-1}}|s_L(\xi)-s_M(\xi)|;
\end{equation}
see~\cite[Section~1.8]{Sc}.

Every convex body is the Hausdorff limit of convex bodies of class $C^\infty_+$; see~\cite[Section~3.4]{Sc}. If $K$ is of class $C^2_+$, then the Gauss map $\nu_K\colon\partial K\to\Sph^{d-1}$ is a diffeomorphism, and
\begin{equation}\label{eq:support-smooth}
s_K(\nu_K(y))=\scalar{y,\nu_K(y)}
\quad\text{for every}\ y\in\partial K.
\end{equation}
We let $S_{d-2}(K,\cdot)$ be the \emph{area measure of order $d-2$} of $K$, which is a non-negative finite Borel measure on $\Sph^{d-1}$. If $K$ is of class $C^2_+$, then
\begin{equation}\label{eq:area-measure-smooth}
 S_{d-2}(K,\cdot)
 =(\nu_K)_\#
 \left(H_{\partial K}\,\mathscr{H}^{d-1}\big|_{\partial K}\right),
\end{equation}
where $H_{\partial K}$ is the mean curvature of $\partial K$ and $(\nu_K)_\#$ is the push-forward under the Gauss map. Area measures are weakly$^*$ continuous with respect to Hausdorff convergence; see~\cite[Section~4.2]{Sc}. The total mass of $S_{d-2}(K,\cdot)$ is
\begin{equation}\label{eq:MK}
 M_K:=S_{d-2}(K,\Sph^{d-1})=d\,W_2^{(d)}(K)>0,
\end{equation}
which equals the total mean curvature of $\partial K$ in $\R^d$ when $K$ is of class $C^2_+$.

Finally, we recall \emph{Minkowski's integral formula} (see also~\cite{Hsiung})
\begin{equation}\label{eq:minkowski-area}
 \int_{\Sph^{d-1}}s_K(\xi)\di S_{d-2}(K,\xi)=P(K).
\end{equation}
For $K$ of class $C^2_+$, by~\eqref{eq:support-smooth} and~\eqref{eq:area-measure-smooth}, identity~\eqref{eq:minkowski-area} reads
\begin{equation}\label{eq:minkowski}
 \int_{\partial K}H_{\partial K}(y)\,\scalar{y,\nu_K(y)}
 \di\mathscr{H}^{d-1}(y)=P(K).
\end{equation}
To prove~\eqref{eq:minkowski}, consider the tangential vector field
$\tau(y)=y-\scalar{y,\nu_K(y)}\,\nu_K(y)$ on the closed hypersurface $\partial K$. Since $\diver_{\partial K}y=d-1$ and $\diver_{\partial K}\nu_K=(d-1)H_{\partial K}$ by~\eqref{eq:mean-curvature-div}, while $\nabla_{\partial K}\scalar{y,\nu_K}$ is orthogonal to $\nu_K$, we have
\[
\diver_{\partial K}\tau
 =(d-1)\,\bigl(1-H_{\partial K}(y)\scalar{y,\nu_K(y)}\bigr).
\]
Since $\tau$ is tangent to $\partial K$, by
\cref{thm:tangential-divergence} we have
\[
 \int_{\partial K}\diver_{\partial K}\tau
 \di\mathscr H^{d-1}=0,
\]
which gives~\eqref{eq:minkowski}.
The general case of~\eqref{eq:minkowski-area} follows by approximation, using~\eqref{eq:hausdorff-support} and the weak continuity of area measures.

\subsection{Mean curvature measure}

For a compact convex set $K\subseteq\R^d$, let $p_K$ be the metric projection onto $K$. Given a Borel set $U\subseteq\R^d$ and $t>0$, we set
\[
 T_t(K,U):=
 \{x\notin K:0<\dist(x,K)\leq t,\ p_K(x)\in U\}.
\]
By the \emph{local Steiner formula}~\cite{federer1959curvature,Sc},
\begin{equation}\label{eq:local-Steiner}
 |T_t(K,U)|=\sum_{j=1}^d a_j(K,U)\,t^j,
\end{equation}
where $a_j(K,\cdot)$ are non-negative finite Borel measures concentrated on $\partial K$, and we define the \emph{normalized mean curvature measure} as $\mu_K^H=\frac{2}{d-1}\,a_2(K,\cdot)$.
If $\partial K$ is of class $C^2$, the normal map $(y,r)\mapsto y+r\nu_K(y)$ has Jacobian $\prod_{i=1}^{d-1}(1+r\kappa_i(y))$, so the area formula gives
\[
 |T_t(K,U)|
 =t\,\mathscr{H}^{d-1}(U\cap\partial K)
 +\frac{d-1}{2}\,t^2
 \int_{U\cap\partial K}H_{\partial K}
 \di\mathscr{H}^{d-1}
 +O(t^3)
 \quad\text{as}\ t\to0^+,
\]
and thus $\mu_K^H=H_{\partial K}\,\mathscr{H}^{d-1}\big|_{\partial K}$.
Taking $U=\R^d$ in~\eqref{eq:local-Steiner} and comparing with~\eqref{eq:Steiner}, we get
\[
\frac{d-1}{2}\,\mu_K^H(\R^d)=\binom d2\,W_2^{(d)}(K),
\quad\text{that is,}\quad
\mu_K^H(\partial K)=d\,W_2^{(d)}(K).
\]
Finally, $\mu_{T(K)}^H=T_\#\mu_K^H$ for every Euclidean isometry $T$, and $\mu_{K_j}^H\weakstarto\mu_K^H$ whenever $K_j\to K$ in Hausdorff distance, also for lower-dimensional compact convex sets.

We record the following result for non-smooth boundaries that will be used below. Here and in the following, for every $x\in K$, we let
\[
 N_K(x):=
 \set*{v\in\R^d:
 \scalar{v,y-x}\leq0
 \text{ for every }y\in K}
\]
be the normal cone to $K$ at $x$.

\begin{lemma}[Edges and points]
\label{lem:edges}
Let $K$ be a convex body in $\R^d$, $d\geq2$, and let
$\Gamma\subseteq\partial K$ be a $(d-2)$-dimensional $C^2$
submanifold along which two boundary pieces of class $C^2$ up to $\Gamma$ meet
with outer unit normals $\nu_1,\nu_2\in\Sph^{d-1}$.
Assume the normal cone of $K$ at every $x\in\Gamma$ is 
\[
 N_K(x)=
 \set*{\lambda_1\nu_1(x)+\lambda_2\nu_2(x):
 \lambda_1,\lambda_2\geq0}.
\]
Then
\begin{equation}\label{eq:edge}
\mu_K^H\big|_{\Gamma}
=
\frac{\arccos\scalar{\nu_1,\nu_2}}{d-1}
\,
\mathscr{H}^{d-2}\big|_{\Gamma}.
\end{equation}
Moreover, if $d\geq3$, then
$\mu_K^H(\set*{x})=0$
for every $x\in\R^d$.
\end{lemma}

\begin{proof}
For every Borel set $E\subseteq\partial K$ and $t>0$, we let $T_t(E):=T_t(K,E)$ be the normal tube defined above.
By the local Steiner formula~\eqref{eq:local-Steiner},
\begin{equation}\label{eq:steiner-tube-coefficient}
 [t^2]|T_t(E)|=\frac{d-1}{2}\mu_K^H(E),
\end{equation}
where $[t^2]$ denotes the coefficient of $t^2$ here and in the following.
Recall that, for every $x\in\partial K$ and $y\in\R^d\setminus K$,
\begin{equation}\label{eq:projection-normal-cone}
p_K(y)=x
\iff
y-x\in N_K(x).
\end{equation}
For $x\in\Gamma$, the vectors $\nu_1(x),\nu_2(x)$ are orthogonal to $T_x\Gamma$, so they lie in the $2$-dimensional normal space $(T_x\Gamma)^\perp$. Moreover, $\nu_2(x)\neq-\nu_1(x)$, since otherwise $K$ would lie between two parallel supporting hyperplanes through $x$, against the fact that $K$ has non-empty interior.
We let
$\theta(x)=\arccos\scalar{\nu_1(x),\nu_2(x)}\in[0,\pi)$.
On the set $\set*{\theta=0}$, the normal cone is a half-line, so the corresponding part of the tube is the image of a $(d-1)$-dimensional set under a Lipschitz map and has zero $\mathscr L^d$-measure. Since the right-hand side of~\eqref{eq:edge} also vanishes there, we may assume that $\theta>0$ on $\Gamma$.
Then $\xi_1=\nu_1$ and the unit vector $\xi_2\in(T_x\Gamma)^\perp$ orthogonal to $\nu_1$ with $\scalar{\xi_2,\nu_2}>0$ form an orthonormal frame of the normal bundle of $\Gamma$, which is of class $C^1$ because $\nu_1$ and $\nu_2$ are. Setting
$\eta(x,\alpha)
 =\cos\alpha\,\xi_1(x)+\sin\alpha\,\xi_2(x)$, we have
\[
 N_K(x)\cap\mathbb S^{d-1}
 =
 \{\eta(x,\alpha):0\leq\alpha\leq\theta(x)\}.
\]
Let $E\subseteq\Gamma$ be a Borel set contained in a relatively
compact coordinate patch of $\Gamma$. By~\eqref{eq:projection-normal-cone}, the normal tube over $E$ is exactly
\[
T_t(E)=\set*{\Phi(x,r,\alpha):
 x\in E,\ 0<r\leq t,\ 0\leq\alpha\leq\theta(x)},
\]
where $\Phi(x,r,\alpha)=x+r\eta(x,\alpha)$.
Moreover, $\Phi$ is injective on this set. Indeed, if $y=\Phi(x,r,\alpha)$, then $x=p_K(y)$, $r=|y-x|$ and $\eta(x,\alpha)=(y-x)/r$, which determines $\alpha\in[0,\theta(x)]$.
Let $\{v_i\}_{i=1}^{d-2}$ be an orthonormal basis of
$T_x\Gamma$. We have
\[
D_{v_i}\Phi
=v_i+rD_{v_i}\eta,
\quad
\partial_r\Phi=\eta,
\quad
\partial_\alpha\Phi=r\partial_\alpha\eta,
\]
and $\{\eta,\partial_\alpha\eta\}$ is an orthonormal
basis of $(T_x\Gamma)^\perp$. Subtracting from each column $D_{v_i}\Phi$ suitable multiples of $\eta$ and $\partial_\alpha\eta$, which does not change the determinant, we obtain
\[
J_d\Phi
=r\left|
\det\left(
\delta_{ij}+r\scalar{D_{v_i}\eta,v_j}
\right)_{i,j=1}^{d-2}
\right|.
\]
Since the frame is of class $C^1$ and the patch is relatively compact, $D_{v_i}\eta$ is bounded, and thus $|J_d\Phi-r|\leq Cr^2$ for a constant $C>0$ independent of $x$, $\alpha$ and $r\in(0,1)$.
Hence, by the area formula, as $t\to0^+$ we get
\[
|T_t(E)|
= \int_E\int_0^{\theta(x)}
\int_0^t
J_d\Phi
\di r
\di\alpha
\di\mathscr H^{d-2}(x)
=
\frac{t^2}{2}
\int_E\theta(x)
\di\mathscr H^{d-2}(x)+O(t^3).
\]
Comparing with~\eqref{eq:steiner-tube-coefficient}, we conclude that
\[
 \mu_K^H(E)
 =
 \frac{1}{d-1}
 \int_E\theta\di\mathscr H^{d-2}.
\]
Since $\Gamma$ can be covered by countably many such patches, this identity holds for every Borel set $E\subseteq\Gamma$, which proves~\eqref{eq:edge}.
Finally, let $x\in\partial K$. By~\eqref{eq:projection-normal-cone},
$T_t(\{x\})
 =
 \bigl(x+(N_K(x)\cap \overline{B}_t)\bigr)\setminus\{x\}$ and thus, by the homogeneity of the normal cone,
$|T_t(\{x\})|
=
t^d|N_K(x)\cap B_1|$.
Therefore, if $d\geq3$, we obtain that
\[
\frac{d-1}{2}
\,
\mu_K^H(\{x\})
=
[t^2]|T_t(\{x\})|
=
[t^2]\bigl(t^d|N_K(x)\cap B_1|\bigr)
=0,
\]
concluding the proof.
\end{proof}

\begin{remark}
\label{rem:polygon}
As a consequence of \cref{lem:edges}, for a planar convex polygon with vertices $x_i\in\R^2$ and interior angles $\alpha_i\in(0,\pi)$, one has that
\begin{equation}\label{eq:polygon}
\mu_K^H=\sum_i(\pi-\alpha_i)\,\delta_{x_i}.
\end{equation}
More generally, the normalized mean curvature measure of a piecewise smooth convex curve is the sum of the classical curvature density on the smooth arcs and the masses at the corners given by~\eqref{eq:polygon}.
\end{remark}

We conclude with the mean curvature measure of a convex body lying in a hyperplane.

\begin{lemma}[Flat bodies]\label{lem:flat}
Let $d\geq2$, let $\Pi\subseteq\R^d$ be an affine hyperplane with unit normal $\nu$, and let $D\subseteq\Pi$ be a convex body in $\Pi$, with relative boundary $\partial_\Pi D$ and perimeter $P(D)=\mathscr H^{d-2}(\partial_\Pi D)$ in $\Pi$. Then
\begin{equation}\label{eq:flat-curvature}
 \mu_D^H=\frac{\pi}{d-1}
\,
 \mathscr{H}^{d-2}\big|_{\partial_\Pi D}.
\end{equation}
In particular,
\begin{equation}\label{eq:flat}
d\,W_2^{(d)}(D)
=
\frac{\pi}{d-1}
\,
P(D).
\end{equation}
\end{lemma}

\begin{proof}
For every $y\in\Pi$ and $s\in\R$, we have
\[
 p_D(y+s\nu)=p_D(y)\quad
\text{and}
\quad
\dist(y+s\nu,D)^2=\dist(y,D)^2+s^2.
\]
Let $T^\Pi_r(D,U)$ denote the relative normal tube of $D$ in $\Pi$. By the local Steiner formula in $\Pi\simeq\R^{d-1}$, we have
\[
\mathscr H^{d-1}\bigl(T^\Pi_r(D,U)\bigr)=\sum_{j=1}^{d-1}a_j^\Pi(D,U)\,r^j
\quad\text{for every}\ r>0,
\]
where $a_1^\Pi(D,U)=\mathscr H^{d-2}(\partial_\Pi D\cap U)$; see~\cite[Section~4.2]{Sc}.
Hence, by Fubini's theorem, for every Borel set $U\subseteq\R^d$ and $t>0$,
\begin{equation*}
\begin{split}
|T_t(D,U)|
&=
2t\,\mathscr{H}^{d-1}(D\cap U)
+
\int_{-t}^t
 \mathscr{H}^{d-1}
\bigl(T^\Pi_{\sqrt{t^2-s^2}}(D,U)\bigr)\di s
\\
&=
2t\,\mathscr{H}^{d-1}(D\cap U)
+\mathscr{H}^{d-2}(\partial_\Pi D\cap U)
\int_{-t}^t\sqrt{t^2-s^2}\di s
\\
&\quad+\sum_{j=2}^{d-1}a_j^\Pi(D,U)\int_{-t}^t(t^2-s^2)^{j/2}\di s.
\end{split}
\end{equation*}
Since $\int_{-t}^t\sqrt{t^2-s^2}\di s=\frac{\pi t^2}{2}$ and $\int_{-t}^t(t^2-s^2)^{j/2}\di s=c_j\,t^{j+1}$ for some $c_j>0$, the coefficient of $t^2$ is $\frac{\pi}{2}\mathscr{H}^{d-2}(\partial_\Pi D\cap U)$. Comparing it with~\eqref{eq:local-Steiner} yields
\[
\frac{d-1}{2}
\,
\mu_D^H(U)
=
\frac{\pi}{2}
\,
 \mathscr{H}^{d-2}(\partial_\Pi D\cap U),
\]
which proves~\eqref{eq:flat-curvature}. Choosing $U=\R^d$ and recalling that $\mu_D^H(\R^d)=d\,W_2^{(d)}(D)$, we get~\eqref{eq:flat}.
\end{proof}

\section{Proof of \texorpdfstring{Theorem~\ref{thm:rigidity}}{Theorem 1.1}}\label{sec:rigidity}
We reduce the rigidity problem to the corresponding result for weighted perimeters in one dimension less by exploiting \cref{lem:flat}.

\begin{lemma}[Thin cylinders]\label{lem:thin}
Let $n\geq2$, $f\in C(\R^n)$ be non-negative, and $\Pi$ be an affine hyperplane with unit normal $\nu$. For a convex body $D\subseteq\Pi$, we let 
\[
 Q_\eps(D)=D\oplus[-\eps,\eps]\nu
\quad \text{for every}\ \eps>0.
\]
Then
\begin{equation}\label{eq:thin-limit}
\lim_{\eps\downarrow0} I_f(Q_\eps(D))
 =\frac{\pi}{n-1}\int_{\partial_\Pi D} f\di\mathscr{H}^{n-2},
 \end{equation}
 where $\partial_\Pi D$ is the relative boundary in $\Pi$.
\end{lemma}

\begin{proof}
Since $Q_\eps(D)\xrightarrow{d_H} D$ as $\varepsilon\to0^+$, by the weak continuity of curvature measures
\[
\lim_{\eps\to0^+} I_f(Q_\eps(D))
 =\int_D f\di\mu_D^H.
\]
The conclusion then follows from~\eqref{eq:flat-curvature} in \cref{lem:flat}, applied with $d=n$.
\end{proof}

\begin{proposition}[Rigidity for continuous weights]\label{prop:smooth-rigidity}
Let $f\in C(\R^n)$ be non-negative and suppose $I_f$ is monotone on nested convex bodies. Then $f$ is constant.
\end{proposition}

\begin{proof}
Fix an affine hyperplane $\Pi$. For two nested convex bodies $D_1\subseteq D_2$ in $\Pi$, the corresponding thin cylinders satisfy $Q_\varepsilon(D_1)\subseteq Q_\varepsilon(D_2)$ for every $\eps>0$. 
Hence, by \cref{lem:thin}, the weighted perimeter
\begin{equation*}
D\mapsto\int_{\partial_\Pi D}f\di\mathscr{H}^{n-2}
\end{equation*}
is monotone on nested convex bodies in $\Pi$.
If $n\geq3$, by~\cite[Th.~1.1]{saracco2024monotonicity}
and the continuity of $f$, we infer that $f$ is
constant on $\Pi$. If $n=2$, the same conclusion
follows from \cref{rem:one-dim}.
Since every pair of points in $\R^n$ lies in an affine hyperplane, $f$ is constant on $\R^n$.
\end{proof}

\begin{remark}[The one-dimensional case]\label{rem:one-dim}
If $n=2$, then $\Pi$ is a line, the convex bodies in $\Pi$ are non-degenerate segments, and the weighted perimeter of a segment $[p,q]\subseteq\Pi$ reduces to $f(p)+f(q)$. In this case, the conclusion of~\cite[Th.~1.1]{saracco2024monotonicity} still holds, by an elementary consideration on the endpoints of segments. Indeed, identify $\Pi$ with $\R$ and fix $x<y$. Choosing $p<x$, the inclusion $[p,x]\subseteq[p,y]$ gives $f(x)\leq f(y)$. Choosing $q>y$, the inclusion $[y,q]\subseteq[x,q]$ gives $f(y)\leq f(x)$. Hence $f(x)=f(y)$, so $f$ is constant on $\Pi$.
\end{remark}

\begin{proof}[Proof of \cref{thm:rigidity}]
The implication
\ref{item:rigidity_const}$\implies$\ref{item:rigidity_mono}
immediately follows from \eqref{eq:intro-M} and the
monotonicity of $W_2$.
Conversely, assume that~\ref{item:rigidity_mono} holds.
Let $(\eta_\eps)_{\eps>0}\subseteq C_c^\infty(\R^n)$ be a family of non-negative
standard mollifiers and set $f_\eps=f*\eta_\eps$ for every $\eps>0$.
By translation equivariance of curvature measures and
Tonelli's theorem, we have
\begin{equation}\label{eq:convolution}
 I_{f_\eps}(K)
 =\int_{\R^n}\eta_\eps(z)I_f(K-z)\di z
\quad
\text{for every}\ 
\varepsilon>0
.
\end{equation}
Since
$A\subseteq B$ implies that $I_f(A-z)\leq I_f(B-z)$ for all $z\in\R^n$, $I_{f_\eps}$ is monotone for every $\eps>0$. 
Therefore, by
\cref{prop:smooth-rigidity}, for each $\eps>0$, $f_\eps=c_\eps$ for some
$c_\eps\geq0$. Moreover, since $f_\eps\to f$ in
$L^1_{\rm loc}(\R^n)$ as $\eps\to0^+$, we also have that 
\[
c_\eps=\frac{1}{\omega_n}\int_{\B^n}f_\eps\di x
\to
\frac{1}{\omega_n}\int_{\B^n}f\di x=c,
\]
and thus $f=c$ a.e.\ in $\R^n$.
To prove (ii), we observe that, for every convex body $L\subseteq\mathbb{R}^n$, Tonelli's theorem yields
\[
 \int_{\R^n}\int_{\partial L}
 \abs{f(x+z)-c}\di\mu_L^H(x)\di z
 =
 \int_{\partial L}\int_{\R^n}
|f(x+z)-c|\di z\di\mu_L^H(x)=0
\]
and thus
\begin{equation}\label{eq:generic-translates}
I_f(L+z)=c\,\M(L)
\quad\text{for a.e.}\ z\in\R^n.
\end{equation}
Fix a convex body $K$ and assume, up to translating
both $K$ and the weight $f$, that $r\B^n\subseteq K$
for some $r>0$.
By convexity, for every $\delta\in(0,1)$, we have that 
\[
(1-\delta)K\oplus\delta r\B^n
\subseteq K
\quad\text{and}\quad
K\oplus\delta r\B^n
\subseteq(1+\delta)K.
\]
Thus, by~\eqref{eq:generic-translates}, we can choose
$z_\delta^\pm\in\delta r\B^n$ such that
\[
 (1-\delta)K+z_\delta^-
 \subseteq K
 \subseteq(1+\delta)K+z_\delta^+.
\]
Since $I_f((1\pm\delta)K+z_\delta^\pm)=c(1\pm\delta)^{n-2}\M(K)$ for every $\delta\in(0,1)$ by~\eqref{eq:intro-M} and~\eqref{eq:homogeneity}, by monotonicity we get
\[
 c(1-\delta)^{n-2}\M(K)
 \leq I_f(K)
 \leq c(1+\delta)^{n-2}\M(K).
\]
Letting $\delta\to0^+$, we obtain that 
$I_f(K)=c\M(K)$,
proving~\ref{item:rigidity_const}.
Finally, if $n=2$, then for every $x\in\R^2$ we may choose
a nondegenerate triangle $T$ with vertices $x,y,z\in\R^2$
such that $f(y)=f(z)=c$. Denoting by $\alpha_x$ the
interior angle at $x$, by~\eqref{eq:polygon} in \cref{rem:polygon} and~\ref{item:rigidity_const} we obtain that 
\[
 0=I_f(T)-c\M(T)
   =(f(x)-c)(\pi-\alpha_x).
\]
Since $\alpha_x<\pi$, we conclude that $f(x)=c$, concluding the proof.
\end{proof}

\begin{example}[Almost-everywhere constancy is insufficient]\label{ex:ae}
 Let $Q=[-1,1]^n$ and let $F$ be any $(n-2)$-dimensional face of $Q$ (a vertex when $n=2$). Set $f=\mathbf1_F$. Then $f=0$ a.e.\ in~$\R^n$, but \cref{lem:edges} gives
\begin{equation*}
I_f(Q)
\geq
\frac{\pi}{2(n-1)}
\,\mathscr{H}^{n-2}(F)
>0.
 \end{equation*}
 Since $F\cap\partial(2Q)=\varnothing$, we have $I_f(2Q)=0$, which violates monotonicity.
\end{example}

\begin{example}[Pointwise constancy is not necessary in higher dimensions]\label{ex:point}
If $n\geq3$, $c\geq0$, and $x_0\in\R^n$, then the weight $f=c+\mathbf1_{\{x_0\}}$ is not pointwise constant. Nevertheless, by the non-atomicity assertion in \cref{lem:edges}, $I_f(K)=c\M(K)$ for every $K\in\Kclass^n$  and thus $I_f$ is monotone.
\end{example}

\section{Proof of \texorpdfstring{Theorem~\ref{thm:cone}}{Theorem 1.5}}\label{sec:cones}

Throughout this section, we let $n\geq3$ and $K\subseteq\R^{n-1}$ be a convex body containing the origin. As in \eqref{eq:cone-definition}, the base is embedded in $\R^n$ as $K\times\{0\}$, and the apex is $he_n$. 
We use the notation of \cref{subsec:support} with $d=n-1$. In particular, $s_K$ is the support function of $K$ on $\Sph^{n-2}$, $S_{n-3}(K,\cdot)$ is its area measure of order $n-3$, and $M_K=(n-1)\,W_2^{(n-1)}(K)$.

Here and in the following, for every $h>0$, we let $G_h\in C([0,\infty))$ be given by
\begin{equation}\label{eq:G}
G_h(s)
=
\begin{cases}
h-s\arctan\!\left(\frac hs\right) & s>0,
\\[1ex]
h & s=0.
\end{cases}
\end{equation}
We note that~$G_h$ in \eqref{eq:G} is positive, strictly decreasing and strictly convex on $[0,+\infty)$. 
Indeed, for every $s>0$, we have that 
\begin{equation*}
G_h'(s)
=
-\arctan\!\left(\frac hs\right)+\frac{hs}{s^2+h^2}<0
\quad
\text{and}
\quad
G_h''(s)=\frac{2h^3}{(s^2+h^2)^2}>0.
\end{equation*}
For the sign of the first derivative, we used the elementary inequality
\begin{equation*}
\arctan(t)>\frac{t}{1+t^2}
\quad
\text{for every}\ t>0. 
\end{equation*}
We additionally observe that, for every $s\ge0$, we can estimate
\begin{equation}\label{eq:G-bound}
 G_h(s)\geq
\frac{h^3}{3(s^2+h^2)},
\end{equation}
thanks to the fact that 
\begin{equation*}
t-\arctan(t)
=
\int_0^t \frac{r^2}{1+r^2}\di r
\geq
\frac{t^3}{3(1+t^2)}
\quad
\text{for every}\ t\ge0,
\end{equation*}
applied with $t=h/s$ for $s>0$, the case $s=0$ being trivial. Moreover, the inequality in~\eqref{eq:G-bound} is strict whenever $h>0$.

\begin{proposition}[Support-function representation]\label[proposition]{prop:representation}
For every convex body $K\subseteq\R^{n-1}$ containing the origin and every $h>0$, it holds
\begin{equation}\label{eq:representation}
D_h(K)
=
\frac1{n-1}
\int_{\Sph^{n-2}}G_h(s_K(\xi))
\di S_{n-3}(K,\xi).
 \end{equation}
 In particular, if $K$ is of class $C^\infty_+$ and $0\in\operatorname{int}K$, then
 \begin{equation}\label{eq:representation-smooth}
 D_h(K)=\frac1{n-1}\int_{\partial K}H_{\partial K}(y)
 G_h(\scalar{y,\nu_K(y)})\di\mathscr{H}^{n-2}(y),
 \end{equation}
 where $H_{\partial K}$ is the mean curvature of $\partial K$ in $\R^{n-1}$.
\end{proposition}

\begin{proof}
Let us first assume that $K$ is of class $C^\infty_+$ and that $0\in\operatorname{int}(K)$. 
Let $\rho_K$ be its Minkowski functional, defined as customary as
 \begin{equation*}
 \rho_K(x)=\inf\{\lambda>0:x\in\lambda K\}
\quad\text{for every}\ x\in\R^{n-1}.
\end{equation*}
Let us set $v=1-\rho_K$ on $K$ and $u=hv$. The lateral surface $\Sigma_h$ of the cone is the graph of $u$ over $K$, up to the apex and the base edge. The function $v$ is concave, Lipschitz on $K$, smooth away from $0$, and vanishes on $\partial K$. Its gradient does not vanish away from $0$, by Euler's identity for $\rho_K$.
We now divide the proof into four steps.

\vspace{1ex}

\textit{Step 1: the edge contribution}.
Set $q=|\nabla u|$ for brevity. By~\eqref{eq:normal-graph}, the outer normal of the lateral graph is given by
\begin{equation*}
\nu_{\Sigma_h}=\frac{(-\nabla u,1)}{\sqrt{1+q^2}}.
 \end{equation*}
 By the locality of curvature measures~\cite{federer1959curvature,Sc}, on the lateral surface $\Sigma_h\setminus\set*{he_n}$, which is smooth, $\mu^H_{C_h(K)}$ coincides with $H_{\Sigma_h}\mathscr H^{n-1}$, while it vanishes on the relative interior of the lower face, which is flat. By \cref{lem:edges}, the apex carries no mass. Along the base edge $\partial K$, the angle between $\nu_{\Sigma_h}$ and the normal $-e_n$ of the lower face equals $\pi-\arctan(q)$. Applying the edge formula and subtracting \eqref{eq:flat}, we obtain
 \begin{equation}\label{eq:edge-deficit}
 D_h(K)=\int_{\Sigma_h}H_{\Sigma_h}\di\mathscr{H}^{n-1}
     -\frac1{n-1}\int_{\partial K}\arctan (q)\di\mathscr{H}^{n-2}.
\end{equation}
The lateral integral is finite. Indeed, $q$ is homogeneous of degree zero, continuous and positive on $K\setminus\{0\}$, so it is bounded from above and from below by positive constants. Moreover, $D^2u$ is homogeneous of degree $-1$ and smooth away from the origin, so $|D^2u(x)|\leq C|x|^{-1}$, which is integrable near the origin in dimension $n-1\geq2$.

\vspace{1ex}

\textit{Step 2: cancellation by a divergence identity.} For $x\in\operatorname{int}(K)\setminus\{0\}$, set $N=-\nabla u/q$. This is the outer normal to the superlevel hypersurface of $u$ through $x$. Denote its mean curvature by $\widetilde H$. In this step, $\diver$ and $\nabla$ denote the Euclidean divergence and gradient in $\R^{n-1}$. Since $N$ is a unit vector field, \eqref{eq:mean-curvature-div} with $d=n-1$ gives $\diver N=(n-2)\,\widetilde H$. Using~\eqref{eq:mean-curvature-graph} with $d=n$, we can compute
\begin{equation*}
\begin{split}
(n-1)\,
H_{\Sigma_h}
\,\sqrt{1+q^2}
&=
\sqrt{1+q^2}
\,
\diver\!\left(\frac{qN}{\sqrt{1+q^2}}\right)
=
q\diver N+\frac{\scalar{\nabla q,N}}{1+q^2}
\\
&=
\big(q-\arctan(q)\big)
\diver N
+
\diver\bigl(N\arctan (q)\bigr).
\end{split}
\end{equation*}
We integrate this identity over $K_\eps:=K\setminus B_\eps^{n-1}(0)$ for small $\eps>0$. The vector field $N\arctan(q)$ is of class $C^1$ up to the boundary of $K_\eps$, so the divergence theorem applies on $K_\eps$. On $\partial K$, we have $N=\nu_K$. On the inner sphere $\partial B^{n-1}_\eps(0)$, the flux is bounded in absolute value by
$(\pi/2)\,\mathscr{H}^{n-2}(\partial B_\eps^{n-1})=(\pi/2)(n-1)\,\omega_{n-1}\eps^{n-2}$,
which tends to zero as $\eps\to0^+$ since $n\geq3$.
Moreover, $q-\arctan(q)$ is bounded and $|\diver N|=(n-2)|\widetilde H|\leq C|x|^{-1}$, by the homogeneity of degree $-1$ of $\diver N$, so both bulk integrals converge as $\eps\to0^+$. Since $\di\mathscr H^{n-1}=\sqrt{1+q^2}\di x$ on the graph of $u$, the area formula and the divergence theorem give
\begin{equation*}
(n-1)\int_{\Sigma_h}H_{\Sigma_h}\di\mathscr{H}^{n-1}
=
(n-2)\int_K\widetilde H\,\big(q-\arctan(q)\big)\di x
+
\int_{\partial K}\arctan(q)
\di\mathscr{H}^{n-2}.
\end{equation*} 
Inserting this identity into \eqref{eq:edge-deficit}, we obtain that
\begin{equation}\label{eq:level-functional}
D_h(K)
=
\frac{n-2}{n-1}
\int_K\widetilde H
\big(h|\nabla v|-\arctan(h|\nabla v|)\big)\di x.
\end{equation}

\vspace{1ex}

\textit{Step 3: homothetic level sets.} We note that, for every $t\in(0,1)$, the superlevel sets of $v$ are
$K_t=\{v\geq t\}=(1-t)K$. 
The gradient of $v$ is homogeneous of degree zero, the mean curvature of the level scales as $(1-t)^{-1}$, and the surface element scales as $(1-t)^{n-2}$. 
Therefore, by the coarea formula, we can compute
\begin{align*}
D_h(K)
&=\frac{n-2}{n-1}\int_0^1\int_{\partial K_t}
\widetilde H\left(h-\frac{\arctan(h\abs{\nabla v})}{\abs{\nabla v}}\right)
\di\mathscr{H}^{n-2}\di t\\
&=\frac1{n-1}\int_{\partial K}H_{\partial K}
\left(h-\frac{\arctan(h\abs{\nabla v})}{\abs{\nabla v}}\right)
\di\mathscr{H}^{n-2},
\end{align*}
 where we used the fact that 
\begin{equation*}
\int_0^1(1-t)^{n-3}\di t=\frac{1}{n-2}.
\end{equation*}
For $y\in\partial K$, Euler's identity and the constancy of $\rho_K$ on $\partial K$ imply that 
\begin{equation*}
1=\scalar{y,\nabla\rho_K(y)}
\quad
\text{and}
\quad
\nabla\rho_K(y)=|\nabla\rho_K(y)|\,\nu_K(y).
 \end{equation*}
 Hence $\abs{\nabla v(y)}=1/\scalar{y,\nu_K(y)}$, which proves \eqref{eq:representation-smooth}. Pushing forward by the Gauss map, by~\eqref{eq:support-smooth} and~\eqref{eq:area-measure-smooth}, gives~\eqref{eq:representation} for $K$ of class $C^\infty_+$.

\vspace{1ex}

\textit{Step 4: approximation.} 
Let $K$ be a general convex body containing $0$. By~\cite[Section~3.4]{Sc}, for every $j\in\N$ there exists a convex body $K_j$ of class $C^\infty_+$ such that $d_H(K_j,K\oplus j^{-1}\B^{n-1})<(2j)^{-1}$. By~\eqref{eq:hausdorff-support}, and since $s_{K\oplus j^{-1}\B^{n-1}}=s_K+j^{-1}\geq j^{-1}$, we get $s_{K_j}\geq(2j)^{-1}$, that is, $(2j)^{-1}\B^{n-1}\subseteq K_j$. In particular, $0\in\operatorname{int}(K_j)$ and~\eqref{eq:representation} holds for $K_j$.
As $j\to\infty$, we have $K_j\to K$ in Hausdorff distance, and hence the following hold:
\begin{enumerate}[label=(\alph*),itemsep=0.5ex,topsep=0.5ex]
\item $s_{K_j}\to s_K$ uniformly on $\Sph^{n-2}$, with values in a fixed compact interval $[0,M]$;
\item $S_{n-3}(K_j,\cdot)\weakstarto S_{n-3}(K,\cdot)$, by the weak continuity of area measures~\cite[Section~4.2]{Sc}, and the total masses $M_{K_j}$ are bounded;
\item $C_h(K_j)\to C_h(K)$ in Hausdorff distance, since the convex hull is $1$-Lipschitz with respect to $d_H$.
\end{enumerate}
Since $G_h$ is uniformly continuous on $[0,M]$, (a) gives $G_h\circ s_{K_j}\to G_h\circ s_K$ uniformly. Together with (b), this shows that the right-hand side of~\eqref{eq:representation} for $K_j$ converges to the one for $K$. By (c) and the continuity of the quermassintegrals in $\R^n$, the left-hand side also converges. This proves \eqref{eq:representation} in full generality, including the case $0\in\partial K$.
\end{proof}

\begin{corollary}\label{prop:jensen}
Under the same assumptions of \cref{thm:cone}, it holds that
\begin{equation}\label{eq:Jensen}
D_h(K)
\geq
\frac{M_K}{n-1}
\,
G_h\left(\frac{P(K)}{M_K}\right).
 \end{equation}
\end{corollary}

\begin{proof}
Normalize $S_{n-3}(K,\cdot)$ to a probability measure by dividing by $M_K>0$. The assertion follows from~\eqref{eq:representation}, the convexity of $G_h$ and~\eqref{eq:minkowski-area}, by Jensen's inequality.
\end{proof}

\begin{proof}[Proof of \cref{thm:cone}]
 Choose $R>0$ so that $K^\sharp=R\,\B^{n-1}$ has the same perimeter as $K$. 
If $n\geq4$, then \eqref{eq:AF-quermass} with $d=n-1$ and $W_1^{(n-1)}(K)=P(K)/(n-1)=\omega_{n-1}R^{n-2}$ give
\begin{equation*}
W_2^{(n-1)}(K)
\geq
\omega_{n-1} \left(\frac{W_1^{(n-1)}(K)}{\omega_{n-1}}\right)^{\frac{n-3}{n-2}}
=
\omega_{n-1}R^{n-3},
\end{equation*}
with equality if and only if $K$ is a ball.
If $n=3$, then $W_2^{(2)}(K)=\omega_2$. In either case, we infer that
\begin{equation}\label{eq:AF}
M_K
\geq 
(n-1)\omega_{n-1} R^{n-3}
=
M_\sharp
\quad
\text{and}
\quad 
\frac{P(K)}{M_K}\leq R.
\end{equation}
Since $G_h$ is positive and decreasing, \cref{prop:jensen} and \eqref{eq:AF} yield that
\begin{equation*}
D_h(K)
\ge 
\frac{M_K}{n-1}G_h\left(\frac{P(K)}{M_K}\right)
\ge 
\frac{M_\sharp}{n-1}G_h(R)
=
\omega_{n-1}R^{n-3}
\left(h-R\arctan\!\left(\tfrac hR\right)\right).
\end{equation*}
For the ball $K^\sharp$, its support function is identically equal to $R$ and thus $M_{K^\sharp}=M_\sharp$. 
Thus~\eqref{eq:representation} gives equality, proving~\eqref{eq:cone-rearrangement}.
We finally consider the equality case. If $n\geq4$, then equality in~\eqref{eq:cone-rearrangement} requires equality in \eqref{eq:AF}, since $G_h(R)>0$. Hence $K$ is a ball. Strict convexity of $G_h$ in Jensen's inequality then forces its support function to be constant up to $S_{n-3}$-negligible sets. 
The area measure of a ball has full support on the sphere, so continuity implies that the support function is constant everywhere and thus the ball must be centered at the origin. 
If $n=3$, then the measure $S_0$ is spherical arc length, independently of $K$. 
Equality in Jensen's inequality again forces the support function to be constant everywhere.
The proof is hence complete. 
\end{proof}

\section{Proof of \texorpdfstring{Theorem~\ref{thm:quantitative}}{Theorem 1.2}}\label{sec:quantitative}

\begin{proposition}[Sharpness]\label{prop:sharpness}
Let $n\geq3$ and $R,L,h>0$. 
If $K=R\,\B^{n-1}$,
$A=K\times[-L,0]$ and $B=A\cup C_h(K)$, then $A\subseteq B$ are two nested convex bodies satisfying
$d_H(A,B)=h$ and
\begin{equation}\label{eq:sharp-example}
W_2(B)-W_2(A)
=
\frac{\omega_{n-1}}
n\, R^{n-3}
 \left(h-R\arctan\!\left(\tfrac hR\right)\right).
\end{equation}
\end{proposition}

\begin{proof}
The convexity of $B$ follows from the concavity of its
horizontal radius profile
\[
r(t)=
\begin{cases}
R, 
& 
t\in[-L,0],
\\
R(1-t/h), 
& 
t\in[0,h].
\end{cases}
\]
Moreover, for every $(x',t)\in C_h(K)$, it holds that 
$p_A(x',t)=(x',0)$ and $\dist((x',t),A)=t$.
Thus $d_H(A,B)=h$, which is attained at $b=he_n$, with
$a=p_A(b)=0$ and transverse section $K$.
Since $A\cap C_h(K)=K$, by~\eqref{eq:valuation}
and \cref{thm:cone} we get
\begin{align*}
W_2(B)-W_2(A)
=
W_2(C_h(K))-W_2(K)
=
\frac{\omega_{n-1}}n \,
R^{n-3}
\,
\left(h-R\arctan\!\left(\tfrac hR\right)\right),
\end{align*}
which proves~\eqref{eq:sharp-example} and concludes the proof.
\end{proof}

\begin{proof}[Proof of \cref{thm:quantitative}]
Since $A\subseteq B$ and $h>0$, by compactness there exists $b\in B$ with $\dist(b,A)=h$. Let $a\in A$ be the metric projection of $b$ onto $A$. The characterization of the projection onto a closed convex set gives
$\scalar{x-a,b-a}\leq0$ for every $x\in A$.
Possibly performing a translation and a rotation, we may assume that $a=0$ and $b=he_n$. 
We hence set 
$B^-=B\cap\{x_n\leq0\}$ and $K=B\cap\{x_n=0\}$.
Since $A\subseteq\{x_n\leq0\}$ has non-empty interior, there exists an interior point of $A$, and thus of $B$, lying strictly below the hyperplane $\{x_n=0\}$, while $b$ lies strictly above it. By convexity, the hyperplane $\{x_n=0\}$ intersects $\operatorname{int}(B)$. Thus $K$ is a convex body in dimension $n-1$ and contains the origin. 
In particular, the radius $R$ in~\eqref{eq:radius} must be positive.
Convexity of $B$ gives $C_h(K)\subseteq B$. We also observe that the union $E=B^-\cup C_h(K)$ is convex. Indeed, a segment joining a point of $B^-$ to a point of $C_h(K)$ lies in $B$ and intersects $\{x_n=0\}$ at a point of $K$; its two pieces belong to the respective sets by convexity. 
We thus have that 
$A\subseteq B^-\subseteq E\subseteq B$.
Applying monotonicity and the valuation identity \eqref{eq:valuation}, with $B^-\cap C_h(K)=K$, yields
\begin{equation}
\label{eq:reduction}
W_2(B)-W_2(A)
\geq W_2(E)-W_2(B^-)
=
W_2(C_h(K))-W_2(K)=\frac1nD_h(K).
\end{equation}
 Finally, \cref{thm:cone} gives \eqref{eq:main-bound}, and \eqref{eq:G-bound} gives \eqref{eq:rational-bound}. 
To characterize equality, observe that \eqref{eq:main-bound} implies strict monotonicity of $W_2$ on full-dimensional convex bodies for $n\geq3$. 
Equality in~\eqref{eq:reduction} therefore forces $A=B^-$ and $B=E$. Equality in \cref{thm:cone} requires $K=R\B^{n-1}$, centered at the origin in the chosen coordinates. Conversely, these conditions imply equality by~\eqref{eq:valuation} and \eqref{eq:cone-rearrangement}.
The sharpness of~\eqref{eq:main-bound} follows from
\cref{prop:sharpness}.
\end{proof}

\begin{remark}[A refined estimate]\label{rem:refined}
If the total mean curvature of the transverse section $K$ is available, combining~\eqref{eq:reduction} with \cref{prop:jensen} gives the possibly stronger bound
\begin{equation*}
W_2(B)-W_2(A)\geq
\frac{M_K}{n(n-1)}
\left(
h-\frac{P(K)}{M_K}
 \arctan\!\left(\frac{h\,M_K}{P(K)}\right)\right),
\end{equation*}
where $M_K=(n-1)\,W_2^{(n-1)}(K)$.
\end{remark}

\section*{Declaration on the use of AI}
AI tools were used during the preparation of this manuscript for language editing and refinement, including the revision of the introduction, the correction of typographical errors and the expansion of some arguments.


\section*{Acknowledgements}
The authors were partially supported by the Istituto Nazionale di Alta Matematica (INdAM), Gruppo Nazionale per l’Analisi Matematica, la Probabilità e le loro Applicazioni (GNAMPA). 
R.~Sannipoli was supported by the grant no.\ 26-21940S
of the Czech Science Foundation. 
G.~Stefani has received funding from INdAM under the INdAM--GNAMPA Project 2026 \textit{Metodi non locali classici e distribuzionali per problemi variazionali} (grant agreement No.\ CUP\_E53\-C25\-002\-010\-001), and from the European Union -- NextGenerationEU and the University of Padua under the 2023 STARS@UNIPD  Starting Grant Project \textit{New Directions in Fractional Calculus -- NewFrac} (grant agreement No.\ CUP\_C95\-F21\-009\-990\-001).

\bibliographystyle{plainurl}
\bibliography{biblio}

\Addresses

\end{document}